\documentclass[11pt,reqno]{amsart}
\usepackage[T1]{fontenc}
\usepackage{lmodern}
\usepackage{amsmath,amssymb}
\usepackage{microtype}
\usepackage{xcolor}
\AtBeginDocument{\begingroup\footnotesize\fontencoding{OT1}\selectfont\endgroup}
\usepackage[hidelinks,pdfencoding=auto]{hyperref}
\hypersetup{
  pdftitle={On the existence of Cartan subalgebras over finite fields},
  pdfauthor={Fabrizio Durante and Salvatore Siciliano},
  pdfkeywords={Cartan subalgebra, modular Lie algebra, finite field, semisimple derivation}}
\newtheorem{theorem}{Theorem}
\newtheorem{lemma}[theorem]{Lemma}
\newtheorem{proposition}[theorem]{Proposition}
\theoremstyle{remark}
\newtheorem{remark}[theorem]{Remark}
\DeclareMathOperator{\ad}{ad}
\DeclareMathOperator{\Der}{Der}
\DeclareMathOperator{\End}{End}
\DeclareMathOperator{\Lie}{Lie}
\newcommand{\Gm}{\mathbb G_m}
\DeclareMathOperator{\gr}{gr}
\DeclareMathOperator{\GL}{GL}
\DeclareMathOperator{\Gal}{Gal}

\DeclareMathOperator{\Div}{div}
\newcommand{\nn}{\underline{n}}
\newcommand{\OO}{\mathcal O}
\newcommand{\id}{\operatorname{id}}
\allowdisplaybreaks[1]
\title[Cartan subalgebras over finite fields]{On the existence of Cartan subalgebras over finite fields}
\author[F. Durante]{Fabrizio Durante}
\author[S. Siciliano]{Salvatore Siciliano}
\address[Both authors]{Dipartimento di Matematica e Fisica \textquotedblleft Ennio De Giorgi\textquotedblright,
Università del Salento, 73100 Lecce, Italy}
\email[F. Durante]{fabrizio.durante@unisalento.it}
\email[S. Siciliano]{salvatore.siciliano@unisalento.it}
\date{}

\begin{document}

\begin{abstract}
The existence of Cartan subalgebras for finite-dimensional Lie algebras
over small finite fields is a long-standing problem in modular Lie theory.
We settle this question for every finite field of characteristic $p>3$,
proving that every finite-dimensional Lie algebra over such a field admits
a Cartan subalgebra with no restriction on the dimension. The main step is
to show that, over any perfect field of characteristic $p>3$, every minimal
ideal of a semisimple Lie algebra contains a nonzero element whose adjoint
action on the whole algebra is semisimple.
\end{abstract}

\maketitle

\section{Introduction}

All Lie algebras considered in this paper are finite-dimensional.
We recall that a subalgebra $H$ of a Lie algebra $L$ over a field $F$ is called a
\emph{Cartan subalgebra} if it is nilpotent and $N_L(H)=H$, where $N_L(H)=\{x\in L\mid [x,H]\subseteq H\}$ is the normalizer of $H$ in $L$.

Cartan subalgebras play a central role in the structure and
representation theory of Lie algebras
(see, e.g., \cite{Barnes, Benkart, Siciliano1, Wilson1, Wilson, W1}).
For a split semisimple Lie algebra in characteristic zero, the root
space decomposition relative to a split Cartan subalgebra is
fundamental both to the classification and to the highest weight
theory of representations.

The usual construction of a Cartan subalgebra starts with an element
$x\in L$ for which the Fitting null component
\[
 L_0(x)=\{y\in L\mid (\ad_L x)^n y=0\text{ for some }n\geq 1\}
\]
has least possible dimension. If $|F|\geq\dim_F L$, then any Engel
subalgebra $L_0(y)$ minimal under inclusion is a Cartan subalgebra
of $L$ by Barnes' theorem \cite[Theorem~1]{Barnes} (see also \cite[proof of Lemma~2.1]{Towers}).
In particular, $L_0(x)$ is then a Cartan subalgebra of $L$.

This argument leaves open only the case of finite fields $F$ with
$|F|<\dim_F L$. Winter \cite[Theorem~2.14]{W1} proved that the Cartan
subalgebras of a restricted Lie algebra are precisely the centralizers
of its maximal tori. Cartan subalgebras exist for solvable Lie algebras
irrespective of the size of the ground field
(see \cite[Corollary~4.4.1.2]{W}).

Let $L$ be a Lie algebra over a perfect field of characteristic
$p>0$ and let $\widetilde L$ be a finite-dimensional restricted Lie
algebra containing $L$. Wilson \cite[Section~2]{Wilson1} showed that
the Cartan subalgebras of $L$ are precisely the centralizers $C_L(T)$
of tori $T$ in $\widetilde L$ which are compatible and saturated
with respect to $L$. This characterization leaves open the question
of the existence of such tori.

The second author showed in \cite[Proposition~2.2]{Siciliano} that a Lie algebra
of least dimension over $F$ without a Cartan subalgebra must be semisimple.

In this paper we
settle the question for Lie algebras over finite fields of characteristic greater than three.

\begin{theorem}\label{main}
Let $L$ be a Lie algebra over a finite field $F$ of characteristic
$p>3$. Then $L$ has a Cartan subalgebra.
\end{theorem}

Together with Barnes' theorem, Theorem~\ref{main} settles the
existence question over every field of characteristic greater than
three. Our proof rests on the following result, which we believe to
be of independent interest.

\begin{theorem}\label{socle}
Let $L$ be a semisimple Lie algebra over a perfect field $F$ of
characteristic $p>3$. For every minimal ideal $I$ of $L$ there exists
$0\ne x\in I$ such that $\ad_L x$ is semisimple.
\end{theorem}

\begin{proof}[Proof of Theorem~\ref{main} assuming Theorem~\ref{socle}]
Suppose that $L$ is a counterexample of least dimension over $F$.
By \cite[Proposition~2.2]{Siciliano}, $L$ is semisimple.
Since $F$ is perfect, Theorem~\ref{socle} yields $0\ne x\in L$ with
$\ad_L x$ semisimple. As $Z(L)=0$, the centralizer $C=C_L(x)$ is a
proper subalgebra of $L$. By minimality, $C$ has a Cartan subalgebra $H$.

We have $x\in Z(C)\subseteq N_C(H)=H$. For $y\in N_L(H)$ it follows
that
\[
 [x,y]\in H\cap [x,L]\subseteq C_L(x)\cap [x,L]=0,
\]
where the last equality holds because the kernel and image of a
semisimple endomorphism intersect trivially. Hence $y\in N_C(H)=H$.
Thus $H$ is a Cartan subalgebra of $L$, a contradiction.
\end{proof}

For a simple Lie algebra over an algebraically closed field of
characteristic $p>3$, Premet \cite{Premet} observed that the existence
of a nonzero semisimple inner derivation follows from the classification.
The difficulty here is to find such a derivation in a given form of the
algebra over $F$.

We first use Block's theorem to reduce the question to absolutely
simple Lie algebras over finite extensions of $F$. For algebras of
Cartan type, Skryabin's results allow us to carry out Premet's
argument over the ground field. We use the maximality of the zero
term of the standard filtration and apply Engel's theorem to its
action on the quotient. For the Melikian algebras we use a gradation over the
algebraic closure. We show that the Lie algebra of every maximal
torus of the automorphism group contains a nonzero inner derivation.
It then suffices to take a maximal torus defined over $F$.

\section{Reduction to absolutely simple Lie algebras}

For a field extension $K/F$ we write $L_K=L\otimes_F K$. We denote
an algebraic closure of $F$ by $\bar F$. Recall that $L$ is
\emph{absolutely simple} if $L_{\bar F}$ is simple.

\begin{lemma}\label{reduction}
Let $F$ be a perfect field of characteristic $p>0$. Suppose that
every absolutely simple Lie algebra over every finite extension of
$F$, including $F$ itself, has a nonzero semisimple inner derivation.
If $L$ is a semisimple Lie algebra over $F$ and $I$ is a minimal ideal
of $L$, then $\ad_L I$ contains a nonzero semisimple endomorphism.
\end{lemma}

\begin{proof}
We first show that it suffices to find $u\in I$ such that
$A=\ad_I u$ is nonzero and semisimple. Since $Z(I)$ is an abelian
ideal of $L$, we have $Z(I)=0$. Hence the map
\[
 \rho\colon L\longrightarrow (L/I)\oplus\Der_F(I),\qquad
 y\longmapsto (y+I,(\ad_L y)|_I)
\]
is an injective Lie homomorphism. Indeed, its kernel is
$I\cap C_L(I)=Z(I)$. As $\rho(u)=(0,A)$, the map $\rho$ intertwines
$\ad_L u$ with the restriction to $\rho(L)$ of the endomorphism
\[
 (v,D)\longmapsto (0,AD-DA)
 \quad\text{of}\quad (L/I)\oplus\End_F(I).
\]
In a basis of $I_{\bar F}$ diagonalizing $A$, with eigenvalues
$\lambda_i$, the matrix units $E_{ij}$ are eigenvectors of
$D\mapsto AD-DA$ with eigenvalues $\lambda_i-\lambda_j$.
Thus the displayed endomorphism is semisimple, as is its restriction
to the invariant subspace $\rho(L)$. Since $\rho$ is injective, it
follows that $\ad_L u$ is semisimple. Moreover, $(\ad_L u)|_I=A\ne0$.

By Block's theorem \cite[Theorem~9.3 and its proof, pp.~457--458]{Block},
we may identify
\[
 I=S\otimes_F B_m,\qquad
 B_m=F[t_1,\ldots,t_m]/(t_1^p,\ldots,t_m^p),
\]
where $S$ is a simple Lie algebra over $F$ and $m\geq 0$, with $B_0=F$.
The algebra $S$ need not be absolutely simple over $F$.

Let $E$ be the centroid of $S$, that is, the commutant of $\ad_S S$
in $\End_F(S)$. Since the adjoint module is irreducible, $E$ is a
division algebra by Schur's lemma. For $a,b\in E$ and $v,w\in S$,
\[
 ab[v,w]=[av,bw]=ba[v,w].
\]
Since $[S,S]=S$, it follows that $E$ is a field. In particular, $E/F$
is a finite extension and the bracket of $S$ is $E$-bilinear.

Regard $S$ as a Lie algebra over $E$. By Jacobson's density theorem
the associative $E$-algebra generated by $\ad_S S$ and the identity
is $\End_E(S)$. Fix an embedding $E\hookrightarrow\bar F$ over $F$.
Extending scalars to $\bar F$, we see that every ideal of
$S\otimes_E\bar F$ is invariant under the full endomorphism algebra
of this vector space. Thus $S$ is absolutely simple over $E$.

By hypothesis we may choose $x\in S$ such that $\ad_S x$ is nonzero
and semisimple over $E$. Since $F$ is perfect, $E/F$ is separable.
Consequently
\[
 S\otimes_F\bar F \simeq
 \bigoplus_{\sigma\colon E\hookrightarrow\bar F}
 S\otimes_{E,\sigma}\bar F,
\]
where $\sigma$ runs through the $F$-embeddings of $E$ into $\bar F$.
The minimal polynomial $f\in E[t]$ of $\ad_S x$ is separable.
On the summand indexed by $\sigma$ the induced endomorphism is
annihilated by the separable polynomial $\sigma(f)$ and is therefore
diagonalizable.
Thus $\ad_S x$ is semisimple also over $F$. Taking $u=x\otimes 1$,
we obtain $\ad_I u=(\ad_S x)\otimes\id_{B_m}$, as required.
\end{proof}

The next observation is implicit in Premet's argument~\cite{Premet}.

\begin{lemma}\label{power}
Let $U$ be a subalgebra of a Lie algebra $S$ over a field of
characteristic $p>0$. Suppose that $\ad_S U$ is closed under $p$-th
powers in $\End(S)$ and that $\ad_S u$ is not nilpotent for some
$u\in U$. Then $U$ contains an element $x$ such that $\ad_S x$ is
nonzero and semisimple.
\end{lemma}

\begin{proof}
Put $D=\ad_S u$ and choose $r$ such that $p^r\geq\dim S$.
Over the algebraic closure write $D=D_s+D_n$ for the Jordan
decomposition of $D$. Since $[D_s,D_n]=0$ and $D_n^{p^r}=0$,
\[
            D^{p^r}=D_s^{p^r}+D_n^{p^r}=D_s^{p^r}
\]
is semisimple. It is nonzero since $D$ is not nilpotent, and
$D^{p^r}\in\ad_S U$ by hypothesis.
\end{proof}

\section{Lie algebras of Cartan type}

We follow Strade \cite[Sections~2.1, 2.5 and 4.2]{Strade} in
distinguishing the terms $L_{(i)}$ of a filtration from the homogeneous
components of a graded Lie algebra. Thus, for a filtered Lie algebra $L$,
we write
\[
 \gr L=\bigoplus_i\gr_i L,\qquad
 \gr_i L=L_{(i)}/L_{(i+1)}.
\]
Write $X^{(\infty)}$ for the stable term of the derived series of $X$.
In Strade's terminology \cite[Definition~4.2.4]{Strade}, a separating
filtration exhibits $L$ as a Lie algebra of Cartan type $X$ if there
is a graded embedding $\psi\colon\gr L\hookrightarrow X(m;\nn)$ with
\[
 X(m;\nn)^{(\infty)}\subseteq\psi(\gr L)\subseteq X(m;\nn).
\]
Here $X\in\{W,S,CS,H,CH,K\}$ and $X(m;\nn)$ carries the $X$-grading.
For the absolutely simple Lie algebras considered below, we shall
use the maximality of the zero term of the standard filtration and
the closure of its adjoint image under $p$-th powers. Both properties
will be needed over the ground field.

\begin{proposition}\label{cartan}
Let $L$ be an absolutely simple Lie algebra over a perfect field $F$
of characteristic $p>3$. If $L_{\bar F}$ is of Cartan type, then $L$
has a nonzero semisimple inner derivation.
\end{proposition}

\begin{proof}
Put $k=\bar F$. Apart from the one-variable case, which we treat
directly, we shall find a subalgebra $U$ of $L$ such that
$\ad_L U$ is closed under $p$-th powers in $\End_F(L)$ and
$\ad_L u$ is not nilpotent for some $u\in U$. These are the two
hypotheses of Lemma~\ref{power}.

\medskip
\noindent\emph{The realization over $F$.}
We explain first why Skryabin's theorem on forms applies to $L_k$.
By the description in \cite[Section~3.3, p.~197]{PS}, we may realize $L_k$
as the stable derived algebra of a Lie algebra of special derivations
stabilizing a finite-dimensional admissible subalgebra $B$ of
$\OO((m))$, the completed divided power algebra over $k$. By \cite[Section~3.3, p.~196]{PS},
$B=\varphi(\OO(m;\nn))$ for some admissible automorphism $\varphi$
of $\OO((m))$. Applying $\varphi^{-1}$, we may therefore take
$B=\OO(m;\nn)$.
In type $W$ we take all special derivations $W(B)$. In the other
types we impose the condition of preserving a volume form, a
Hamiltonian form, or the $B$-submodule generated by a contact form,
respectively.

For the volume and Hamiltonian forms there is a small point concerning
coefficients. In the notation of \cite[Section~3.3]{PS} the form is
$\omega=(\exp u)\omega'$, where $\omega'$ and $du$ have coefficients
in $B$ and $u$ has zero constant term. The divided power exponential
$\exp u=\sum_{a\geq0}u^{(a)}$ is a unit of $\OO((m))$. For $D\in W(B)$ one has $D(u)=(du)(D)\in B$, and the
rule for special derivations gives
\[
 D(\exp u)=(\exp u)D(u),\qquad
 D(f\exp u)=\bigl(D(f)+fD(u)\bigr)\exp u\quad (f\in B).
\]
Thus $B\exp u$ is a free $B$-module of rank one stable under $W(B)$.
Taking this coefficient module in \cite[Section~1]{Sk} gives exactly
the same equation $D\omega=0$. For a contact form put $Q=\ker\omega$.
For $E\in Q$ one has
\[
                  (D\omega)(E)=-\omega([D,E]).
\]
Since $\omega$ generates the annihilator of $Q$, the condition
$D\omega\in B\omega$ is equivalent to $[D,Q]\subseteq Q$.

It follows from \cite[Theorem~1.1 and the remark on p.~1407]{Sk}
that the simple algebras in question are, in Skryabin's notation,
\[
 W,\qquad S'(\omega),\qquad H''(\omega),\qquad K'(\omega).
\]
As in \cite[(1.2)--(1.5), p.~1406]{Sk}, we include the one-variable
Witt algebras in the contact case and the special algebras in two
variables in the Hamiltonian case. The primes here denote Skryabin's
distinguished ideals.
For instance, in the graded Hamiltonian model the simple algebra is
denoted by $H(2r;\nn)^{(2)}$ in \cite[Section~4.2]{Strade}.

Now apply \cite[Theorem~6.3, pp.~1447--1448]{Sk} with ground field
$k$ and subfield $F$. The extension $k/F$ is separable, and the
exceptions in Tables~2 and~4 of \cite[p.~1407]{Sk} occur only for
$p=2,3$. Thus $L$ itself is of Cartan type over $F$.
More precisely, the proof of that theorem yields a finite-dimensional
Lie--Cartan pair $(R,W)$ over $F$ for which $L$ satisfies the
corresponding condition in \cite[(1.2)--(1.5)]{Sk}. As $F$ is perfect,
the pair is split~\cite[p.~1405]{Sk}. Thus we may choose coordinates
over $F$ in which
\[
 R=\OO(m;\nn),\qquad
 W=W(m;\nn)=\bigoplus_{i=1}^m R\partial_i,\qquad L\subseteq W.
\]
In each case $L$ contains the corresponding simple ideal listed above
\cite[pp.~1406, 1409]{Sk}. As $L$ is simple, it coincides with that
ideal.

\medskip
\noindent\emph{The zero term of the filtration.}
Write $\nn=(n_1,\ldots,n_m)$ and let $\epsilon_i$ be the $i$-th
unit vector. The algebra $R$ has basis
\[
 x^{(a)}=x_1^{(a_1)}\cdots x_m^{(a_m)}
 \qquad(0\leq a_i<p^{n_i}).
\]
Put $x_i=x^{(\epsilon_i)}$ and set $x^{(a)}=0$ if $a$ is outside
this range. The multiplication and the special derivations satisfy
\[
 x^{(a)}x^{(b)}=\binom{a+b}{a}x^{(a+b)},\qquad
 \partial_i(x^{(a)})=x^{(a-\epsilon_i)}
\]
for basis elements, where the binomial coefficient is the product
of the corresponding binomial coefficients in the $m$ coordinates.
Write $R_{(j)}$ for the span of the basis elements with
$|a|=\sum_i a_i\geq j$. Then $\mathfrak m=R_{(1)}$ is the maximal
ideal of $R$.

If $m=1$, the contact form in \cite[(1.5), p.~1406]{Sk} has zero
kernel. Thus $K(\omega)=N_W(0)=W(1;n_1)$, which is simple, so
$L=W(1;n_1)$. The divided power identity
$x_1 x_1^{(j-1)}=j x_1^{(j)}$ for $j>0$ gives
\[
 [x_1\partial_1,x_1^{(j)}\partial_1]
       =(j-1)x_1^{(j)}\partial_1\qquad (0\leq j<p^{n_1}).
\]
The term $j=0$ gives the eigenvalue $-1$. Thus $\ad_L(x_1\partial_1)$
is nonzero and diagonal over $F$.

Suppose now that $m\geq2$. We recall the standard filtration in
each case \cite[pp.~1409--1410]{Sk}. For $W,S,H$ it is given by
\[
       L_{(j)}=L\cap\bigoplus_{i=1}^{m}R_{(j+1)}\partial_i
       \qquad(j\geq-1).
\]
For the contact algebra put $C=K(\omega)$ and let $M$ be the free
$R$-module of rank one in which $\omega$ takes its values. Write
$Q=\ker\omega$. By the contact condition, $\omega(W)=M$ and
$W=C\oplus Q$ as $F$-spaces, where $C=N_W(Q)$
\cite[pp.~1406, 1409]{Sk}. Hence $\omega|_C\colon C\to M$ is an
$F$-linear isomorphism. Indeed, its kernel is $C\cap Q=0$ and its
image is $\omega(C+Q)=M$. Set
\begin{align*}
 C_{(-2)}&=C,\qquad C_{(-1)}=\{D\in C\mid\omega(D)\in\mathfrak m M\},\\
 C_{(j)}&=\{D\in C_{(j-1)}\mid[D,C_{(-1)}]\subseteq C_{(j-1)}\}
                  \qquad(j\geq0).
\end{align*}
The filtration on $L=K'(\omega)$ is given by $L_{(j)}=L\cap C_{(j)}$.
To see why $C_{(0)}=N_C(C_{(-1)})$, let $D\in C$ act on $M$ by
$D\cdot\omega(Y)=\omega([D,Y])$ for $Y\in W$. This is well defined
since $[D,Q]\subseteq Q$. The bracket rule gives
\[
 D\cdot(fu)=D(f)u+f(D\cdot u)\qquad(f\in R,\ u\in M).
\]
Thus $D$ normalizes $C_{(-1)}$ precisely when it preserves
$\mathfrak m M$. Taking $u$ to be a generator of $M$ shows that
this is equivalent to $D(\mathfrak m)\subseteq\mathfrak m$.
Such a $D$ lies in $\mathfrak m W$, so $\omega(D)\in\mathfrak m M$
and $D\in C_{(-1)}$. The assertion now follows from the defining
recursion at $j=0$ \cite[p.~1410]{Sk}.

In all four cases, therefore,
\[
 U=L_{(0)}=\{D\in L\mid D(\mathfrak m)\subseteq\mathfrak m\}
           =L\cap\mathfrak m W.
\]
Indeed, if $D=\sum_i f_i\partial_i$ preserves
$\mathfrak m$, then $f_i=D(x_i)\in\mathfrak m$ for each $i$.
Conversely, these conditions imply $D(R)\subseteq\mathfrak m$.

\medskip
\noindent\emph{Closure under $p$-th powers.}
We claim that $D^p\in U$ for every $D\in U$, where $D^p$ denotes
composition in $\End_F(R)$. The Leibniz rule in characteristic $p$
shows that $D^p$ is a derivation of $R$, and clearly it preserves
$\mathfrak m$. The point is to prove that $D^p$ still belongs to $L$.

The split pair $(R,W)$ is filtered. Its filtration on $R$ agrees
with that of \cite[p.~1409]{Sk}, since for $j\geq2$ we have
\[
 R_{(j)}=\{f\in R_{(j-1)}\mid D(f)\in R_{(j-1)}
                 \text{ for all }D\in W\},
\]
as is seen by applying the $\partial_i$ to the divided power monomials.

By \cite[Theorem~2.1, p.~1412]{Sk}, for a filtered Lie--Cartan pair
$(R,W)$ in characteristic $p>3$, the zero term of the standard
filtration is a $p$-subalgebra of $\Der_F(R)$ in the Witt, special
and contact cases. In the Hamiltonian case, part~(b) gives the same
conclusion provided $p>2$ and
\[
             H''(\omega)\subseteq L\subseteq H(\omega).
\]
These conditions hold since $p>3$ and $L=H''(\omega)$ in this case.
Thus $D^p\in U$ for every $D\in U$. This assertion concerns the zero term
of the filtration and requires no $p$-mapping on $L$.

For $Y\in L$, left and right multiplication by $D$ in $\End_F(R)$
commute. Hence
\[
 (\ad_L D)^p(Y)
 =\sum_{j=0}^p(-1)^j\binom pj D^{p-j}YD^j
 =D^pY-YD^p.
\]
We have proved $(\ad_L D)^p=\ad_L(D^p)\in\ad_L U$, as required.

\medskip
\noindent\emph{Maximality and the application of Engel's theorem.}
Put $P=L_k$ and $\mathfrak n=\mathfrak m\otimes_F k$. Since
$\mathfrak n$ is nilpotent and $R_k/\mathfrak n\simeq k$, it is
the maximal ideal of $R_k$. The subalgebra $U$ is the kernel of the
$F$-linear map
\[
 L\longrightarrow\operatorname{Hom}_F(\mathfrak m,R/\mathfrak m),\qquad
 D\longmapsto\bigl(f\mapsto D(f)+\mathfrak m\bigr).
\]
Extension of scalars preserves this kernel. Consequently
\[
 U_k=\{D\in P\mid D(\mathfrak n)\subseteq\mathfrak n\}
     =P\cap\mathfrak n W_k.
\]
By the description above applied to the split pair $(R_k,W_k)$,
$U_k$ is the zero term of the standard filtration of $P$, also in the
contact case. This identification is independent of the realization.
Indeed, by \cite[Theorem~5.1]{Sk}, every isomorphism between two
such filtered deformations preserves the zero term, since $p>3$
excludes the cases in Tables~2 and~4. Thus $U_k$ corresponds to
$P_{(0)}$ in \cite[Section~3.3, p.~196]{PS}.

By \cite[Theorem~4.2.6]{Strade}, $P_{(0)}$ is the unique proper
subalgebra of maximal dimension in $P$. It follows that $U$ is a
maximal subalgebra of $L$. Indeed, if $U\subsetneq J\subsetneq L$
for a subalgebra $J$, then $U_k\subsetneq J_k\subsetneq P$.
Moreover $U\ne0$, since every one-dimensional subspace of $P$
is a proper subalgebra.

\begin{samepage}
Suppose that $\ad_L D$ is nilpotent for every $D\in U$. Then each
$D\in U$ acts nilpotently on the nonzero $U$-module $L/U$. By
Engel's theorem there is a nonzero coset $y+U$ annihilated by $U$.
Hence $[U,y]\subseteq U$ and $y\notin U$, so that
\[
                 U\subsetneq N_L(U)\subseteq L.
\]
Maximality gives $N_L(U)=L$. This makes $U$ a nonzero proper ideal
of the simple Lie algebra $L$, a contradiction. Hence $\ad_L D$ is
not nilpotent for some $D\in U$. Lemma~\ref{power} completes the proof.\qedhere
\end{samepage}
\end{proof}

\section{Gradations and semisimple inner derivations}

Let $k=\bar F$. For a $\mathbb Z$-graded Lie algebra
$P=\bigoplus_{i\in\mathbb Z}P_i$ over $k$, the \emph{degree derivation}
$\delta$ is defined by $\delta(v)=iv$ for $v\in P_i$. In fact, for
$u\in P_i$ and $v\in P_j$ we have
\[
 \delta([u,v])=(i+j)[u,v]=[\delta(u),v]+[u,\delta(v)].
\]
The indices in the gradation are integers, whereas their images in
$k$ occur as eigenvalues of $\delta$. Thus in characteristic $p$ a
nontrivial gradation can have zero degree derivation.

\begin{lemma}\label{torus}
Let $L$ be a Lie algebra over a perfect field $F$, and put $P=L_k$.
Suppose that $P$ admits a $\mathbb Z$-gradation for which the degree
derivation is inner and nonzero. Then $L$ has a nonzero semisimple
inner derivation.
\end{lemma}

\begin{proof}
Write $\delta=\ad_P z$ with $z\in P$. Neither $z$ nor the homogeneous
components $P_i$ are assumed to be defined over $F$. We shall descend
a space of inner derivations by using maximal tori. Throughout this
proof tori are algebraic groups, and their Lie algebras are viewed as
spaces of endomorphisms via the given representation.

\medskip
\noindent\emph{The automorphism group.}
Choose an $F$-basis of $L$, and let $\mathcal A$ be the reduced
closed subgroup of $\GL(P)$ whose $k$-points are the Lie algebra
automorphisms of $P$. The equations
\[
           g[u,v]=[gu,gv]\qquad(u,v\in P)
\]
need only be imposed on pairs of basis vectors. Their coefficients
are the structure constants of $L$ in the chosen basis and hence
belong to $F$. In particular, applying $\sigma\in\Gal(k/F)$ to the
entries of the matrix of an automorphism again gives an automorphism.
The resulting map on $\mathcal A(k)$ is a homeomorphism for the
Zariski topology, since applying $\sigma$ to the coefficients of
polynomials takes closed sets to closed sets. It fixes the identity
and therefore preserves $\mathcal A^\circ(k)$.

As $F$ is perfect, $k/F$ is Galois. Since $\mathcal A^\circ$ is reduced
over $k$, its $k$-points are schematically dense. Galois descent for
closed subgroups \cite[1.54(b)]{Milne} therefore gives an algebraic
subgroup $G$ of $\GL(L)$ over $F$ with $G_k=\mathcal A^\circ$.
It is smooth and connected, as these properties hold over $k$.
We shall use the inclusion $\Lie(G_k)\subseteq\Der_k(P)$. Indeed, if
$D\in\Lie(G_k)$, then $1+\varepsilon D$ preserves the bracket over
$k[\varepsilon]/(\varepsilon^2)$. Comparing coefficients of
$\varepsilon$ gives $D[u,v]=[Du,v]+[u,Dv]$. We do not require
$\Lie(G_k)=\Der_k(P)$.

\medskip
\noindent\emph{The torus defined by the gradation.}
Consider the homomorphism
\[
 \lambda\colon\Gm\longrightarrow\GL(P),\qquad
 \lambda(t)v=t^iv\qquad(v\in P_i)
\]
over $k$. Its matrix in a homogeneous basis is diagonal with Laurent
monomials as entries. For $u\in P_i$ and $v\in P_j$ we have
\[
 [\lambda(t)u,\lambda(t)v]=t^{i+j}[u,v]=\lambda(t)[u,v].
\]
Since $\Gm$ is reduced and connected, $\lambda$ factors through
$\mathcal A^\circ=G_k$. We compute its differential
using the same algebra of dual numbers. For every
$i\in\mathbb Z$, including $i<0$, we have
\[
 \lambda(1+\varepsilon)v=(1+\varepsilon)^iv
                   =v+\varepsilon iv\qquad(v\in P_i).
\]
Thus $d\lambda_1(1)=\delta$.

For completeness, let $I=\{i\in\mathbb Z\mid P_i\ne0\}$ and let
$a$ be the positive generator of the subgroup of $\mathbb Z$
generated by $I$. Such an $a$ exists since $\delta\ne0$. Moreover,
in positive characteristic $p$ we have $p\nmid a$. The homomorphism
$\lambda$ is the composite of $t\mapsto t^a$ with
\[
 \mu\colon\Gm\longrightarrow\GL(P),\qquad
 \mu(t)v=t^{i/a}v\quad(v\in P_i,\ i\in I).
\]
Since the integers $i/a$ have greatest common divisor one, the
Laurent monomials $t^{i/a}$ and their inverses generate $k[t,t^{-1}]$.
Thus $\mu$ is a closed immersion into the diagonal torus in the
chosen basis. As $t\mapsto t^a$ is surjective, the image of $\lambda$
is a one-dimensional torus. Choose a maximal torus $T$ of $G_k$
containing it. With $A=\ad_P P\subseteq\End_k(P)$ we obtain
\begin{equation}\label{innerint}
              0\ne\delta\in\Lie(T)\cap A.
\end{equation}

\medskip
\noindent\emph{Passage to a maximal torus defined over $F$.}
For any $g\in G_k(k)$ and $y\in P$ we have
\[
  g(\ad_P y)g^{-1}=\ad_P(gy),\qquad
  \Lie(gTg^{-1})=g\Lie(T)g^{-1}.
\]
In particular $gAg^{-1}=A$. All maximal tori of $G_k$ are conjugate
\cite[Theorem~17.10]{Milne}. It follows from {\normalcolor\eqref{innerint}} that
$\Lie(T')\cap A\ne0$ for every maximal torus $T'$ of $G_k$. Indeed, if
$T'=gTg^{-1}$, the intersection contains $g\delta g^{-1}=\ad_P(gz)$.

By \cite[Corollary~17.83]{Milne} there is a torus $T_0$ in $G$ defined
over $F$ such that $(T_0)_k$ is maximal in $G_k$. Put
\[
 B=\Lie(T_0),\qquad C=\ad_L L,\qquad V=\End_F(L).
\]
Under $V\otimes_F k=\End_k(P)$ we have
$B\otimes_F k=\Lie((T_0)_k)$ by base change for tangent spaces and
$C\otimes_F k=A$ by linearity of the adjoint representation.
To pass to the intersection, observe that $B\cap C$ identifies with
the kernel of the map $B\oplus C\to V$, $(b,c)\mapsto b-c$.
Extension of scalars preserves this kernel. Hence
\[
       (B\cap C)\otimes_F k=\Lie((T_0)_k)\cap A\ne0.
\]
In particular $B\cap C$ contains a nonzero $F$-endomorphism
$D=\ad_L x$ with $x\in L$.

\medskip
\noindent\emph{Semisimplicity.}
The torus $(T_0)_k$ is split, so $P$ is the direct sum of the spaces
\[
 P_\chi=\{v\in P\mid tv=\chi(t)v\text{ for all }t\in T_0(k)\},
\]
where $\chi$ runs through the weights of $(T_0)_k$ on $P$.
Differentiating this action gives
\[
       (D\otimes 1)v=d\chi_1(D\otimes 1)v\qquad(v\in P_\chi),
\]
where $\Lie(\Gm)$ is identified with $k$. Thus $D\otimes 1$ is
diagonalizable on $P$. This proves the assertion without any splitting
assumption on $T_0$ over $F$.
\end{proof}

\section{Proof of Theorem~\ref{socle}}

\begin{proof}[Proof of Theorem~\ref{socle}]
Every finite extension of $F$ is perfect. By Lemma~\ref{reduction}
it therefore suffices to prove that every absolutely simple Lie algebra
$S$ over a perfect field $F$ of characteristic $p>3$ has a nonzero
semisimple inner derivation. Put $k=\bar F$ and $P=S_k$. By the
classification theorem of Premet and Strade \cite[Theorem~1.1]{PS08},
$P$ is classical, of Cartan type, or a Melikian algebra in
characteristic $5$.

Suppose first that $P$ is classical. Then $P$ is restrictable
\cite[Section~3.1]{PS}. Put $V=\End_F(S)$ and $A=\ad_S S$. Under
the identification $V\otimes_F k=\End_k(P)$ we have
$A\otimes_F k=\ad_P P$. Extending an $F$-basis of $A$ to one of $V$
shows that
\[
                   (A\otimes_F k)\cap V=A.
\]
For $D\in A$ we have $D^p\in V$, and its extension to $k$ belongs
to $\ad_P P$ by restrictability. Hence $D^p\in A$. Since $S$ is
simple, Engel's theorem gives $u\in S$ such that $\ad_S u$ is not
nilpotent. Apply Lemma~\ref{power} with $U=S$.

If $P$ is of Cartan type, the assertion follows from
Proposition~\ref{cartan}.

Finally suppose that $p=5$ and $P$ is a Melikian algebra. We verify
the hypothesis of Lemma~\ref{torus} using the gradation of depth
three in \cite[Section~4.3]{Strade} (see also
\cite[proof of Proposition~6.1]{PS08}). Write
$\nn=(n_1,n_2)$, $\OO=\OO(2;\nn)$ and $W=W(2;\nn)$, now over $k$.
In this realization
\[
 P=\mathcal M(n_1,n_2)=\OO\oplus W\oplus\widetilde W,
\]
where $\widetilde W$ is a vector space copy of $W$. Write
$\widetilde E$ for the image of $E\in W$ in this copy. For homogeneous
$f\in\OO$ and $E\in W$ the degrees are
\[
 \deg_{\mathcal M} f=3\deg f-2,\qquad
 \deg_{\mathcal M} E=3\deg E,\qquad
 \deg_{\mathcal M}\widetilde E=3\deg E+2,
\]
where $\deg x_i=1$ and $\deg\partial_i=-1$. We only need the action
of $W$ on the three summands. In addition to the bracket in $W$,
the multiplication table \cite[(4.3.1)]{Strade} gives
\begin{align*}
 [D,f]&=D(f)-2\Div(D)f,\\
 [D,\widetilde E]&=\widetilde{[D,E]}+2\Div(D)\widetilde E
                         \qquad(D,E\in W,\ f\in\OO)
\end{align*}
(see also \cite[Section~3.4]{PS}). Here
$\Div(f_1\partial_1+f_2\partial_2)=\partial_1(f_1)+\partial_2(f_2)$.

Put $h=x_1\partial_1+x_2\partial_2$ and $z=3h\in P_0$.
Since $x_i\partial_i(x^{(a)})=a_i x^{(a)}$, we have $h(f)=d\,f$
for $f$ of degree $d$ in $\OO$. Also $[h,\partial_i]=-\partial_i$,
so $[h,E]=eE$ for $E$ of degree $e$ in $W$. As $\Div(h)=2$, we get
\begin{align*}
 [z,f]&=3(d-4)f=(3d-2)f,\\
 [z,E]&=3eE,\\
 [z,\widetilde E]&=3(e+4)\widetilde E=(3e+2)\widetilde E.
\end{align*}
Since $k$ has characteristic $5$, the reductions in the first and
third lines follow from $12\equiv 2\pmod{5}$. Thus $\ad_P z$
is the degree derivation of $\mathcal M(n_1,n_2)$. It is nonzero
since $[z,1]=-2\cdot 1$ on the summand $\OO$. Lemma~\ref{torus}
now completes the proof.
\end{proof}

\begin{samepage}
\begin{remark}
The reduction in Lemma~\ref{reduction} and the proof of
Theorem~\ref{main} from Theorem~\ref{socle} work in every positive
characteristic. Thus if a Lie algebra over a finite field $F$ of
characteristic $2$ or $3$ has no Cartan subalgebra, there is an
absolutely simple Lie algebra over a finite extension of $F$ whose
only semisimple inner derivation is zero.
\end{remark}
\end{samepage}

\medskip
\noindent\textit{Use of AI tools.} The authors used OpenAI's ChatGPT to
assist in developing the arguments, checking examples and preparing
the manuscript. Both authors have reviewed and verified the entire
manuscript and take full responsibility for its contents.

\end{document}